\documentclass[11pt,a4paper]{article}
\usepackage[T1]{fontenc}
\usepackage{lmodern,amsmath,amssymb,amsthm}
\usepackage[margin=28mm,top=26mm,bottom=25mm,headheight=14pt]{geometry}
\usepackage[expansion=false]{microtype}
\usepackage{fancyhdr}
\newtheorem{thm}{Theorem}[section]
\newtheorem{lem}[thm]{Lemma}
\newtheorem{prop}[thm]{Proposition}
\newtheorem{cor}[thm]{Corollary}
\theoremstyle{remark}

\newcommand{\R}{\mathbb R}

\newcommand{\E}{\mathbb E}
\newcommand{\Prob}{\mathbb P}
\newcommand{\one}{\mathbf{1}}
\newcommand{\dd}{\,\mathrm d}
\newcommand{\cP}{\mathcal P}
\newcommand{\cQ}{\mathcal Q}
\newcommand{\cB}{\mathcal B}
\newcommand{\cW}{\mathcal W}
\newcommand{\cD}{\mathcal D}
\newcommand{\supp}{\operatorname{supp}}
\newcommand{\dist}{\operatorname{dist}}

\title{A phase transition for prevalent logarithmic divergence in Besov spaces}
\author{Samuel Nicolay\\[3pt]\small Universit\'e de Li\`ege, D\'epartement de Math\'ematique, Belgium}
\date{}
\begin{document}
\maketitle
\begin{abstract}
We compare two conditions for pointwise regularity of order $s>0$. The first requires the normalized $L^p$ error of local polynomial approximation on balls of radius $r$ to be $O(r^s)$ as $r\to0$. The second imposes the corresponding bound on the local $\ell^p$ norm of the wavelet coefficients at each finer scale separately. In the real Besov space $B_{p,q}^s(\R^d)$, $1\le p<\infty$, $1\le q\le\infty$, both conditions hold almost everywhere for every function if $q\le p$. If $p<q$, a Baire generic function fails the wavelet condition everywhere. This failure is also prevalent when $q=\infty$ or $s\le s_c=d(1/p-1/q)$. For $p<q<\infty$ and $s>s_c$, however, a prevalent function satisfies the wavelet condition on a set of full Hausdorff dimension in every open ball. More precisely, whenever $q<\infty$ and $s>s_c$, including the entire range $q\le p$, a prevalent function exhibits all logarithmic loss exponents from $0$ to $\max(1/p,1/2)$ simultaneously, each on a set of full Hausdorff dimension in every open ball. In all cases the two conditions agree almost everywhere for a prevalent function.
\end{abstract}
\normalsize

\section{Introduction}

Pointwise regularity is commonly measured by the rate at which a function can be approximated by a polynomial on balls of decreasing radius centred at a given point. Wavelet coefficients provide a natural way of testing this regularity, since they describe the oscillations of the function at different locations and scales. A difficulty arises, however, when estimates on individual scales are combined to recover an approximation bound. In the case of pointwise H\"older regularity, an example of Meyer, reported by Jaffard \cite{J91}, shows that a logarithmic loss in this passage can be unavoidable. We investigate the corresponding phenomenon for local polynomial approximation in \(L^p\). How large can this loss be, and how frequently does it occur for a typical function in a Besov space?%\cite[Sections~3--4]{J91}

Consider $p=2$. Suppose that on the ball $B(x,r)$ of centre $x$ and radius $r$ the approximation error is a sum of $N$ orthogonal terms of equal norm, one per scale. Its norm is $\sqrt N$ times the norm of a single term. If $N$ is of order $\log(1/r)$, this accounts for the difference between the two error rates $r^s$ and $r^s\sqrt{\log(1/r)}$. They give the same power exponent. Only the first guarantees an error of order $O(r^s)$.

Theorem~\ref{main} below gives the following example. In $B_{2,4}^s(\R)$ with $s>1/4$, a prevalent function exhibits every logarithmic loss exponent from $0$ to $1/2$ on sets of Hausdorff dimension one in every open interval. For a Baire generic function in the same space, the wavelet condition fails at every point. When $0<s\le1/4$, everywhere failure is both residual and prevalent.

Fix $s>0$ and $1\le p<\infty$. In their work on elliptic partial differential equations, Calder\'on and Zygmund \cite{CZ} introduced pointwise smoothness classes based on polynomial approximation. Following \cite{LN}, we say that $f\in L^p_{\rm loc}(\R^d)$ belongs to $T_p^s(x)$ if there are $C,r_0>0$ and a polynomial $P$ of degree strictly less than $s$ such that%\cite[(2)]{LN}
\begin{equation}\label{CZ}
 r^{-d/p}\|f-P(\cdot-x)\|_{L^p(B(x,r))}\le Cr^s
 \qquad(0<r<r_0).
\end{equation}
To measure departures from this estimate we use the normalized error
\begin{equation}\label{err}
 E_j(f,x)=2^{j(s+d/p)}
 \inf_{\deg P\le\lfloor s\rfloor}\|f-P(\cdot-x)\|_{L^p(B(x,2^{-j}))},
 \qquad j\ge0.
\end{equation}
Thus $E_j$ measures the error in units of the expected rate $2^{-js}$ after normalization by the radius. For nonintegral $s$, boundedness of this sequence is equivalent to \eqref{CZ}. At integer orders we adopt the finite difference convention of \cite{LN}. The polynomial may then have degree $s$ and depend on $j$. Section~\ref{sec:local} explains why this matters.%\cite[Definition~3.5 and (10)]{LN}

We recall the wavelet notation of \cite{J04,LN}. Let $\Lambda_j$ be the family of half-open dyadic cubes of side $2^{-j}$ in $\R^d$. Write $\lambda_j(x)$ for the unique member containing $x$ and $3\lambda$ for the union of a cube $\lambda$ and its neighbours of the same size, including those meeting it only at a vertex. Let $\varphi$ be a scaling function and let $\psi^{(\varepsilon)}$, $\varepsilon\in\{0,1\}^d\setminus\{0\}$, be the mother wavelets of a real, compactly supported orthonormal wavelet basis of $L^2(\R^d)$. We specify the regularity and vanishing moment assumptions in Section~\ref{sec:local}. We use the $L^\infty$ normalization for the coefficients. For $\mathbf{n}\in\mathbb Z^d$ and $j\ge0$, put
\[
 \lambda_{j,\mathbf{n}}^{(\varepsilon)}=2^{-j}\mathbf{n}+2^{-j-1}(\varepsilon+[0,1)^d),
\]
\[
 c_{j,\mathbf{n}}^{(\varepsilon)}=2^{jd}\int_{\R^d}f(y)\psi^{(\varepsilon)}(2^jy-\mathbf{n})\dd y .
\]
We write $\lambda=\lambda_{j,\mathbf{n}}^{(\varepsilon)}$ and $c_\lambda=c_{j,\mathbf{n}}^{(\varepsilon)}$. Each wavelet at scale $j$ is thus indexed by one of the $2^d-1$ children of its dyadic cube corresponding to $\varepsilon\ne0$. In particular, the index cube has side $2^{-j-1}$. We write $\Lambda_j^{(\varepsilon)}=\{\lambda_{j,\mathbf{n}}^{(\varepsilon)}:\mathbf{n}\in\mathbb Z^d\}$ for the indices of type $\varepsilon$. Sums over $\varepsilon$ run over all nonzero binary vectors of length $d$.

For a set $F$ of wavelet indices, write $\|c\|_{\ell^p(F)}^p=\sum_{\lambda'\in F}|c_{\lambda'}|^p$. For $\lambda\in\Lambda_j$ and $k\ge j$, let
\[
 \Lambda_k(\lambda)=
 \bigcup_\varepsilon\{\lambda'\in\Lambda_k^{(\varepsilon)}:\lambda'\subset\lambda\}.
\]
Thus $\Lambda_k(\lambda)$ collects the wavelet indices at scale $k$ inside $\lambda$, with one index of each type per subcube of side $2^{-k}$. Following \cite{LN}, we define the scalewise $p$-leaders of $\lambda$ and at $x$, respectively, by
\begin{equation}\label{leader}
 d_\lambda^p(f)=\sup_{k\ge j}2^{(j-k)d/p}\|c\|_{\ell^p(\Lambda_k(\lambda))},
 \qquad
 d_j^p(f,x)=\max_{\substack{\lambda\in\Lambda_j\\
                       \lambda\subset 3\lambda_j(x)}}d_\lambda^p(f).
\end{equation}
The superscript $p$ denotes an index, not a power. At each scale $k$ we take a $p$-mean over the subcubes of $\lambda$, summing over the wavelet types. We call these leaders scalewise because \eqref{leader} takes the supremum of the resulting means. The $p$-leaders of \cite{JML} instead sum their $p$-th powers over the scales before taking the $p$-th root. If exactly $N$ scales contribute the same positive mean, the latter convention gives a value $N^{1/p}$ times as large. This accumulation across scales is precisely what \eqref{leader} leaves uncontrolled.

For $f\in B_{p,q}^s(\R^d)$, $1\le q\le\infty$, Proposition~\ref{localprop} gives, with $\gamma_p=\max\{1/p,1/2\}$,
\begin{equation}\label{sandwich}
 \sup_j E_j(f,x)<\infty
 \ \Longrightarrow\ \sup_j 2^{js}d_j^p(f,x)<\infty
 \ \Longrightarrow\ E_j(f,x)=O((1+j)^{\gamma_p}).
\end{equation}
At a fixed point $x$, the middle condition defines a Banach space with the norm given in Section~\ref{sec:local}. Here we fix $f$ and ask where this condition holds. Write
\[
 W_s(f)=\{x\in\R^d:\sup_{j\ge0}2^{js}d_j^p(f,x)<\infty\}.
\]
The converse to the first implication fails precisely on the set
\[
 \cD_s(f)=\{x\in W_s(f):\sup_{j\ge0}E_j(f,x)=\infty\}.
\]
How far can the normalized errors diverge from a bounded sequence? For $x\in\cD_s(f)$ define the logarithmic loss exponent by
\[
 \beta_s(f,x)=\limsup_{j\to\infty}
       \frac{\log(1+E_j(f,x))}{\log(2+j)}.
\]
Equivalently, it is the infimum of all $\beta\ge0$ such that $E_j(f,x)=O((1+j)^\beta)$. Since $j=\log_2(1/r)$ at radius $r=2^{-j}$, this is the exponent of the logarithmic correction to the approximation rate. For example, $E_j(f,x)\asymp j^\beta$ with $\beta>0$ gives exponent $\beta$, whereas $E_j(f,x)\asymp\log(2+j)$ gives exponent zero despite divergence. The spectrum records the Hausdorff dimension of the set on which each loss occurs,
\[
 \mathcal S(f,\beta)=
 \dim_H\{x\in\cD_s(f):\beta_s(f,x)=\beta\}.
\]
We adopt the convention that the empty set has Hausdorff dimension $-\infty$. By \eqref{sandwich} only $\beta\in[0,\gamma_p]$ can occur.

A property of elements of a Banach space $X$ is prevalent if it holds on a Borel set $\mathcal A$ admitting a compactly supported Borel probability $\rho$ on $X$ such that $\rho(\mathcal A-f)=1$ for every $f\in X$ \cite{HSY}. We use the word residual for a set containing a dense $G_\delta$. The complement of a prevalent set is called shy.

We work with real-valued functions. For $s>0$, $1\le p<\infty$ and $1\le q\le\infty$, set $\cB=B_{p,q}^s(\R^d)$, $s_c=d(1/p-1/q)$. Let $f_{-1}$ denote the scaling part and $c_k$ the array of coefficients at wavelet scale $k$, including all types. For a basis as in Section~\ref{sec:local}, we use the equivalent Besov norm \cite{Meyer,Triebel}
\begin{equation}\label{bes}
 \|f\|_{\cB}=\|f_{-1}\|_p+\|(e_k)_{k\ge0}\|_{\ell^q},
 \qquad e_k=2^{k(s-d/p)}\|c_k\|_{\ell^p}.
\end{equation}
When $q=\infty$, write $b_{p,\infty}^s$ for the closed subspace where $e_k\to0$. Equivalently, it is the closure of the finite wavelet expansions, including scaling terms. Indeed one can first truncate the scales and then approximate each remaining $\ell^p$ array by a finitely supported one. The converse follows from \eqref{bes}.

\begin{thm}\label{main}
Let $d\ge1$, $s>0$, $1\le p<\infty$ and $1\le q\le\infty$.
\begin{enumerate}
\item If $q\le p$, then for every $f\in\cB$, almost every $x\in\R^d$ belongs to $W_s(f)$ and satisfies
$\sum_{j\ge0} E_j(f,x)^p<\infty$.
If $p<q$, then $W_s(f)=\varnothing$ for a residual set of $f\in\cB$, and $|W_s(f)|=0$ prevalently in $\cB$.
\item If $q<\infty$ and $s\le s_c$, or if $q=\infty$ and $s>0$, then $W_s(f)=\varnothing$ prevalently in $\cB$.
\item If $q<\infty$ and $s>s_c$, then prevalently in $\cB$, $\mathcal S(f,\beta)=d\quad\text{for every }0\le\beta\le\gamma_p$. A single prevalent set works for all $\beta$. The dimension assertion holds in every nonempty open set, as shown in Corollary~\ref{locfull}.
\end{enumerate}
For $q=\infty$, the first two conclusions also hold in the closed subspace $b_{p,\infty}^s$.
\end{thm}

For $q\le p$, part~1 gives $E_j(f,x)\to0$ almost everywhere. Thus, for almost every $x$, the best local $L^p$ approximation error on $B(x,2^{-j})$, multiplied by $2^{jd/p}$, is $o(2^{-js})$. Since $s_c\le0$, part~3 applies for every $s>0$. The exceptional set $\cD_s(f)$ is then null for every function, yet for a prevalent function each of its level sets has full Hausdorff dimension locally. When $p<q<\infty$ and $s>s_c$, even the larger set $W_s(f)$ is prevalently null.

Jaffard and Meyer \cite{JM} studied the spectrum of pointwise smoothness in Besov spaces at the critical index $s=d/p$. Here we test local regularity at the ambient Besov order $s$ for every $s>0$, and the threshold for prevalent failure when $p<q<\infty$ is $s_c=d/p-d/q$. Fraysse and Jaffard \cite{FJ} established prevalent multifractal behaviour in Sobolev spaces.

The prevalent multifractal formalism of Loosveldt and Nicolay \cite{WLM} compares the local and ambient weights through the exponential growth rate of their quotient. In our case this quotient is $2^{js}(1+j)^{-\beta}/2^{js}=(1+j)^{-\beta}$. Its lower and upper Boyd indices are both zero for every $\beta\ge0$, since the ratios of terms $n$ scales apart lie between $(1+n)^{-\beta}$ and $1$. The compatibility condition in \cite{WLM} requires the common index to fall below $-d/p$ for some member of the family. Thus \cite{WLM} does not apply directly to these logarithmic weights.

The starting point of the present work is the near-characterization in \cite{LN}. Under an auxiliary positive Besov regularity assumption it gives a logarithmic correction in the reverse wavelet implication. Theorems~4.4 and 4.5 of \cite{LN} address the necessity of the logarithm at a prescribed point for $p=\infty$ and $p=1$ in spaces already subject to the wavelet condition at that point. For $1<p<\infty$, the calculation following Theorem~4.5 in \cite{LN} gives a factor $2^{m/p}$ in the $L^p$ norm of a block of $2^m$ consecutive scales. The authors explain why this construction falls short of a full logarithmic factor. We work in the full ambient Besov space and let the spatial point vary. For $p>2$, filling a small cube at each of many successive scales produces a loss of order $\sqrt j$. This complements the disjoint-support construction for $p\le2$.%\cite[Theorem~3.8]{LN}\cite[pp.~15--16]{LN}

Esser and Jaffard \cite{EJ} study the growth of individual wavelet terms at a point. Bayart \cite{Bayart} determines multifractal spectra for the rates of convergence and divergence of the partial sums. Here divergence refers to the unboundedness of the normalized local approximation errors $E_j(f,x)$ at points where the wavelet bound holds. This can occur even when the wavelet series converges uniformly. Indeed, let $f_k$ denote the sum of all wavelet terms at scale $k$. By bounded overlap and \eqref{bes},
\[
 \|f_k\|_\infty\lesssim 2^{-k(s-d/p)}\|f\|_{\cB}\qquad(k\ge0).
\]
For $s>d/p$ this bound is summable in $k$, yet part~3 still gives the full spectrum of logarithmic losses for finite $q$.

\section{Strategy of the proof}

After the local estimates of Section~\ref{sec:local}, we prove part~1 of Theorem~\ref{main} in Section~\ref{sec:category} and part~2 in Section~\ref{sec:empty}. Sections~\ref{sec:restore}--\ref{sec:final} prove part~3.

Why does the threshold $s_c$ arise? For every $s>0$ and every $0<t<d$, the packets of Section~\ref{sec:packet} already give a single function in $B_{p,1}^s$ for which all the level sets have dimension at least $t$. Prevalence requires more. For each $t$ we need a random perturbation $G$ whose law is independent of $f$ and for which, for every fixed $f\in\cB$, the same dimension bounds hold almost surely for $f+G$. When $p<q<\infty$, this is precisely where the restriction $s>s_c$ enters.

In Section~\ref{sec:restore} we translate a Cantor set at random. For $q\le p$, part~1 gives uniformly bounded normalized errors on a subset of positive Cantor measure for almost every translation. For $p<q$, we first add a random wavelet series with sparse integer-valued normalized coefficients. At successful points these cancel the nearest integers to the normalized coefficients of $f$ in selected neighbourhoods. Success through scale $n$ has probability at least $\exp(-Cn^\theta)$ for some $\theta<1$. A second moment estimate for a measure-valued martingale then gives a measure of finite energy supported on the successful set.

In Section~\ref{sec:labels} we label the cylinders by independent fair bits. A uniform energy estimate ensures that every infinite bit sequence occurs, up to a finite prefix, on a set of dimension at least $t$. The packets of Section~\ref{sec:packet} convert a limiting frequency of ones into a logarithmic loss exponent equal to $\gamma_p$ times that frequency. Choosing the frequency $\beta/\gamma_p$ gives all exponents simultaneously. Finally, the $F_\sigma$ formulation in Section~\ref{sec:final} avoids a measurable choice of witnessing measures.

\section{Local estimates and prevalence}\label{sec:local}

\subsection{Polynomial approximation at integer and noninteger orders}

Put $m=\lfloor s\rfloor+1$, $a=s+d/p$, and let $\cP_{m-1}$ denote the polynomials of total degree at most $m-1$. Write
\[
 T(f,x)=\sup_{j\ge0}E_j(f,x).
\]
We record why the convention in \eqref{err} matters.

If $s$ is nonintegral and $T(f,x)<\infty$, choose $P_j\in\cP_{m-1}$ in the original spatial coordinates so that
\[
 2^{ja}\|f-P_j\|_{L^p(B(x,2^{-j}))}\le T(f,x)+1.
\] On $B(x,2^{-j-1})$, the mean $L^p$ norm of $P_j-P_{j+1}$ is $O(2^{-js})$. By rescaling and equivalence of norms on $\cP_{m-1}$,
\[
 |\partial^\alpha(P_j-P_{j+1})(x)|\lesssim 2^{-j(s-|\alpha|)}
 \qquad(|\alpha|\le\lfloor s\rfloor).
\]
The right-hand sides are summable. The limiting Taylor coefficients define one polynomial $P_x$, and summation from $j$ onwards gives
\[
 \sup_{B(x,2^{-j})}|P_x-P_j|\lesssim 2^{-js}.
\]
Comparing adjacent dyadic radii gives \eqref{CZ} with $P(h)=P_x(x+h)$. Conversely, given $P$ as in \eqref{CZ}, take $P_j=P(\cdot-x)$ for all $j$.

For $s=n$ a positive integer the top-order estimate need not be summable. In one dimension take $f(y)=y^n\log|y|$ near zero, with a smooth cut-off away from zero and $f(0)=0$. On $(-r,r)$, $P_r(y)=y^n\log r$ gives mean error $O(r^n)$ by dilation. No fixed polynomial of degree less than $n$ gives this bound. A nonzero term of lower degree would dominate $f$ near zero, and the zero polynomial leaves a factor of order $|\log r|$. Thus the theorem at integer orders concerns \eqref{err}.

By Whitney's inequality on balls \cite{DL}, $E_j(f,x)$ is comparable to
\[
 2^{ja}\sup_{|h|\le2^{-j}}\|\Delta_h^m f\|_{L^p(B_h(x,2^{-j}))},
\]
where $\Delta_h f(z)=f(z+h)-f(z)$ and $B_h$ consists of the starting points of segments of increment $mh$ contained in the ball. A fixed factor in the step bound is absorbed by subdividing the step. Consequently the spectrum agrees with the one defined by finite differences.

\subsection{Wavelet coefficients and an equivalent form of the leaders}

We assume that $\varphi$ and the wavelets $\psi^{(\varepsilon)}$ are of class $C^R$, where $R>m+d$ is an integer, and that each wavelet has at least $R$ vanishing moments. For $\lambda=\lambda_{k,\mathbf{n}}^{(\varepsilon)}$, put $z_\lambda=2^{-k}\mathbf{n}$,
\[
 \psi_\lambda(y)=\psi^{(\varepsilon)}(2^k y-\mathbf{n}).
\]
Thus $z_\lambda$ is the vertex with minimal coordinates of the parent of $\lambda$. The wavelet part at scale $k$ is
\[
 f_k=\sum_\varepsilon\sum_{\lambda\in\Lambda_k^{(\varepsilon)}}c_\lambda\psi_\lambda,
\]
with
\[
 c_\lambda=2^{kd}\int_{\R^d}f(y)\psi_\lambda(y)\dd y .
\]
In the estimates we use two rescalings of the same coefficients,
\[
 b_\lambda=2^{-kd/p}c_\lambda,\qquad u_\lambda=2^{ks}c_\lambda .
\]
The first measures the $L^p$ size of a wavelet term. The second divides the coefficient by the expected size at order $s$. Thus $b_\lambda=2^{-ka}u_\lambda$. We write $b_k,u_k$ for the corresponding arrays at scale $k$. When several functions are involved, we write $c_\lambda(f)$, $b_\lambda(f)$ and $u_\lambda(f)$, and similarly for the corresponding arrays. In these coordinates \eqref{bes} gives
\[
 e_k=2^{-kd/p}\|u_k\|_{\ell^p}=2^{ks}\|b_k\|_{\ell^p}.
\]
Bounded overlap gives $\|f_k\|_p\lesssim 2^{-ks}e_k$, so the expansion converges in $L^p$. The constants in $\lesssim$ and $\asymp$ may depend on the fixed parameters and the basis.

For measurability and comparison of grids we use open balls. Write
\[
 \Lambda_k(x,r)=\bigcup_\varepsilon\{\lambda\in\Lambda_k^{(\varepsilon)}:|z_\lambda-x|<r\}.
\]
Fix $C_*>4\sqrt d$ and put
\begin{equation}\label{W}
 \cW(f,x)=\sup_{k\ge j\ge0}2^{ja}
 \|b\|_{\ell^p(\Lambda_k(x,C_*2^{-j}))}.
\end{equation}
Then $W_s(f)=\{x:\cW(f,x)<\infty\}$. Indeed, for $\lambda\in\Lambda_j$,
\[
 2^{js}d_\lambda^p(f)=\sup_{k\ge j}2^{ja}\|b\|_{\ell^p(\Lambda_k(\lambda))}.
\]
All indices contributing to $d_j^p(f,x)$ have their parent vertices in the ball of \eqref{W}. Conversely the ball and its associated fine cubes are contained in $3\lambda_{j-c}(x)$ for a fixed integer $c$ and $j\ge c$. Replacing a maximum by the $\ell^p$ sum over these neighbours costs at most $3^{d/p}$. The first $c$ levels are controlled by \eqref{bes}. Any fixed enlargement of the radius in \eqref{W} is therefore allowed at the cost of a constant and a term bounded by the ambient norm.

\begin{prop}\label{localprop}
For $1\le p<\infty,\ 1\le q\le\infty$ and $s>0$,
\begin{align}
 \cW(f,x)&\lesssim T(f,x)+\|f\|_{\cB},\label{necessary}\\
 E_j(f,x)&\lesssim (1+j)^{\gamma_p}(\cW(f,x)+\|f\|_{\cB}).\label{sufficient}
\end{align}
If $T(g,x)<\infty$, adding $g$ preserves the two membership conditions, as well as the value of $\beta_s(f,x)$ wherever it is defined.
\end{prop}
\begin{proof}
For \eqref{necessary}, the wavelets in \eqref{W} are supported in $B(x,C2^{-j})$. For any $P\in\cP_{m-1}$, cancellation and H\"older's inequality give
\[
 |b_\lambda|\lesssim\|f-P\|_{L^p(\supp\psi_\lambda)} .
\]
Sum the $p$-th powers at fixed $k$ by bounded overlap and enlarge the ball to the next dyadic radius. The first levels are controlled by taking $P=0$.

Put $U=\cW(f,x)+\|f\|_{\cB}$. For $k<j$, the coefficients of wavelets meeting $B(x,2^{-j})$ satisfy $|c_\lambda|\lesssim U2^{-ks}$ by \eqref{W} at scale $k$. Hence the sum of Taylor remainders for $-1\le k<j$, using polynomials of degree $m-1$, has local norm at most
\[
 CU 2^{-j(m+d/p)}\bigl(1+\sum_{0\le k<j}2^{k(m-s)}\bigr)
 \lesssim U2^{-ja}.
\]
Choose $J=\lceil (1+a/s)(j+1)\rceil$. The tail starting at $J$ has global $L^p$ norm at most $CU2^{-Js}$. For $j\le k<J$, let $g_k$ be the sum of wavelets of $f_k$ meeting the ball. Then $\|g_k\|_p\lesssim U2^{-ja}$.

For $p=1$ sum these norms. For $1<p<\infty$, unconditionality in $L^p$ \cite{Meyer} and the scalar Khintchine inequalities give
\[
 \bigl\|\sum_k g_k\bigr\|_p
 \lesssim \bigl(\E\bigl\|\sum_k\vartheta_k g_k\bigr\|_p^p\bigr)^{1/p}
 \lesssim\bigl\|\bigl(\sum_k|g_k|^2\bigr)^{1/2}\bigr\|_p
\]
for independent fair signs. For $p\le2$ take the $p$-th power and use subadditivity of the power $p/2$. For $p\ge2$ use the triangle inequality in $L^{p/2}$ after squaring. The bound is $CU2^{-ja}(J-j)^{\gamma_p}$. This proves \eqref{sufficient}. Finally the quotient norm gives
\begin{equation}\label{stability}
 |E_j(f+g,x)-E_j(f,x)|\le E_j(g,x).
\end{equation}
Together with \eqref{necessary} and the triangle inequality for $\cW$, this proves the stability assertion.
\end{proof}

\subsection{Independence of the grid and the basis}

For a wavelet basis $\Psi$, write $\cW_\Psi(f,x)$ for the quantity in \eqref{W} computed in that basis. Its value may depend on $\Psi$. The next proposition shows that its finiteness is independent of the basis and of the position of the dyadic grid. The use of balls in \eqref{W} allows us to compare the two grids by enlarging the radius by a fixed factor.
\begin{prop}\label{invariance}
Let $\Psi$ and $\Psi'$ be two orthonormal wavelet bases of $L^2(\R^d)$ satisfying the assumptions of this section. For every $f\in\cB$ and $x\in\R^d$,
\[
 \cW_{\Psi'}(f,x)\lesssim
 \cW_\Psi(f,x)+\|f\|_{\cB}.
\]
The comparison holds in both directions. The constants for a translated basis are independent of the translation. In particular, if $\tau_y f(z)=f(z-y)$, then $W_s(\tau_y f)=y+W_s(f)$.
\end{prop}
\begin{proof}
Use coordinates $b_\lambda$ in both systems. Let $A_{k,l}$ send the coefficients at scale $l$ in the first system to their contribution at scale $k$ in the second. The matrix entries vanish for disjoint supports. For intersecting supports their moduli are at most
\[
 C\begin{cases}
  2^{-(k-l)(R+d/p)}& \text{if } k\ge l\\
  2^{-(l-k)(R+d/p')}& \text{if }k<l
 \end{cases},
 \qquad 1/p+1/p'=1 .
\]
Indeed the synthesis wavelet at scale $l$ carries the factor $2^{ld/p}$ and the analysing wavelet at scale $k$ carries $2^{kd/p'}$. Subtracting the Taylor polynomial of degree $R-1$ of the coarser wavelet on the finer support contributes $2^{-R|k-l|}$, and the volume of that support gives the remaining factor. When $k\ge l$, at most a bounded number of entries occur per row and at most $C2^{d(k-l)}$ per column. For $k<l$ the roles are reversed. The bound by the $1/p$ power of the maximum column sum times the $1/p'$ power of the maximum row sum therefore gives
\[
 \|A_{k,l}\|_{\ell^p\to\ell^p}\lesssim 2^{-R|k-l|}.
\]
The same bound holds for every restriction to rows and columns. For the scaling part the estimate is $C2^{-Rk}$, by the first Taylor argument with $l=0$.

Fix $k\ge j$ and restrict the rows to the ball in \eqref{W}. A contributing column at scale $l$ has its reference vertex within $C2^{-\min(j,l)}$ of $x$. By the enlargement observation following \eqref{W}, the norm of these columns of the input vector is at most $CU2^{-a\min(j,l)}$, where $U=\cW_\Psi(f,x)+\|f\|_{\cB}$. The restricted output norm is at most
\[
 CU\bigl(2^{-Rk}+\sum_{l\ge j}2^{-R|k-l|}2^{-ja}
             +\sum_{0\le l<j}2^{-R(k-l)}2^{-la}\bigr)
 \lesssim U2^{-ja},
\]
since $R>a$. The expansion can be paired term by term by $L^p$ convergence. Interchanging the systems proves equivalence. All bounds use only support diameters, overlap, smoothness and moments. They apply unchanged to translated grids with their translated reference vertices. Translating both the function and the basis now gives the last assertion.
\end{proof}

\subsection{The spaces at a fixed point}

Fix $x$ and retain the ambient space $\cB$. For $\delta\ge0$ put
\[
 T_\delta(f,x)=\sup_{j\ge0}(1+j)^{-\delta}E_j(f,x),
\]
\[
 L_s(f,x)=\sup_{j\ge0}2^{js}d_j^p(f,x).
\]
Thus $T_0=T$. Define
\[
 \mathcal T_\delta(x)=\{f\in\cB:T_\delta(f,x)<\infty\},
\]
\[
 H_p^s(x)=\{f\in\cB:L_s(f,x)<\infty\}.
\]
The dependence on the ambient Besov space is understood. Equip these spaces respectively with the norms $\|f\|_{\cB}+T_\delta(f,x)$, $\|f\|_{\cB}+L_s(f,x)$. Both are Banach spaces. Indeed the added seminorms are suprema of continuous seminorms on $\cB$. If a sequence is Cauchy in either norm and $f^{(n)}\to f$ in $\cB$, lower semicontinuity applied to $f^{(n)}-f^{(n')}$ as $n'\to\infty$ gives convergence in the stated norm. The comparison following \eqref{W} and Proposition~\ref{invariance} show that the norm on $H_p^s(x)$ is independent of the chosen wavelet basis up to equivalence. Proposition~\ref{localprop} yields continuous inclusions
\begin{equation}\label{chain}
 \mathcal T_0(x)\hookrightarrow H_p^s(x)
 \hookrightarrow\mathcal T_{\gamma_p}(x).
\end{equation}
For nonintegral $s$, $\mathcal T_0(x)=\cB\cap T_p^s(x)$. In particular $W_s(f)$ is the set of points $x$ such that $f\in H_p^s(x)$, and $\cD_s(f)$ consists of those for which $f\in H_p^s(x)\setminus\mathcal T_0(x)$. Corollary~\ref{fixedloss} below establishes strictness and describes the typical loss in the middle space.

\subsection{Measurability and countable intersections}
For fixed $j$, $E_j$ is jointly continuous in $f,x$. Translate the ball to the origin and use continuity of translation in $L^p$ and the Lipschitz property of distance to the polynomial subspace. The open balls in \eqref{W} make $\cW$ jointly lower semicontinuous by positivity of the summands. In particular the set of $f$ for which $W_s(f)\ne\varnothing$ is a countable union of closed sets, by projecting $\{\cW\le M\}$ over compact spatial boxes. The condition $|W_s(f)|=0$ is Borel as well. Indeed on a compact box the measure of the closed section $\{\cW\le M\}$ is upper semicontinuous by reverse Fatou.

We will use countable intersections of prevalent properties, also for the nonseparable space with $q=\infty$. For the $n$-th property restrict a witnessing probability to a compact subset of positive mass and diameter at most $2^{-n}$, normalize and translate it into the ball of radius $2^{-n}$ about zero. This preserves the witnessing property for every translate of the Borel set. The sum of independent variables with the resulting laws converges uniformly on the compact product of their supports. Its law has compact support. Conditioning on every variable but the $n$-th proves the assertion for that property, hence for the countable intersection.

\section{Category and the Lebesgue measure of the wavelet set}\label{sec:category}

We first prove the assertion for $q\le p$ in part~1 of Theorem~\ref{main}. In fact, for every $f\in\cB$,
\begin{equation}\label{integrated}
 \sum_{j\ge0}\|E_j(f,\cdot)\|_{L^p(\R^d)}^p
 \lesssim \|f\|_{\cB}^p \qquad(q\le p).
\end{equation}
Write $e_{-1}=\|f_{-1}\|_p$. For $k\ge j$, using the zero polynomial and integrating in $x$ gives
\[
 \|E_j(f_k,\cdot)\|_p
 \le |B(0,1)|^{1/p}2^{js}\|f_k\|_p
 \lesssim 2^{-(k-j)s}e_k .
\]
For $-1\le k<j$, take the Taylor polynomial of $f_k$ at $x$ of degree $m-1$. If $\mathfrak{r}_k(x,h)$ is its remainder at $x+h$, the integral remainder formula, Minkowski's inequality and translation invariance give
\[
 \|\mathfrak{r}_k(\cdot,h)\|_p\lesssim
 |h|^m\sum_{|\alpha|=m}\|\partial^\alpha f_k\|_p
 \lesssim |h|^m2^{k(m-s)}e_k .
\]
The last bound follows by differentiating the wavelets and using bounded overlap, with a fixed constant for the scaling part. Integrating the $p$-th power in $h$ over $B(0,2^{-j})$ and multiplying the resulting norm by $2^{ja}$ gives
\[
 \|E_j(f_k,\cdot)\|_p\lesssim 2^{-(j-k)(m-s)}e_k .
\]
By subadditivity these bounds sum over finite collections of scales. Passing to the limit by $L^p$ convergence and Fatou's lemma bounds $\|E_j(f,\cdot)\|_p$ by a discrete convolution of $(e_k)$ with the two geometric kernels above. Both geometric kernels are summable since $m>s>0$. Young's inequality on sequences and $\ell^q\subset\ell^p$ give \eqref{integrated}. Hence $T(f,x)<\infty$ almost everywhere, and \eqref{necessary} gives the assertion about $W_s(f)$.

We now assume $p<q$ and prove the remaining assertions of part~1. Work first in a fixed half-open unit cube $U$ with integer vertices. For each integer $M\ge1$, divide $U$ into $N=2^n$ equal half-open strips along the first coordinate. Assign to each strip a distinct scale $j\ge n$. Fix a wavelet type $\varepsilon_0$. Require $|u_\lambda|>M$ for every $\lambda\in\Lambda_j^{(\varepsilon_0)}$ contained in the corresponding strip. For fixed assignments this is an open condition involving finitely many coordinates.

The union over $n$ and assignments is dense. Indeed, increase each indicated modulus by $2M$, keeping the sign when nonzero. The perturbation costs at most $CMN^{-1/p}$ per scale in \eqref{bes}, hence at most
\[
 CMN^{1/q-1/p}\to0
\]
in $\cB$. Only finitely many coefficients change, so the argument also applies in $b_{p,\infty}^s$. Every $x\in U$ then has $\cW(f,x)>M$ by using $k=j$ in \eqref{W}. Intersect over integer $M$ and over a countable tiling by unit cubes. This proves the category assertion.

Choose $h$ in the resulting residual set, so that $W_s(h)=\varnothing$. For any fixed $f,x$, there is at most one $v\in[0,1]$ for which $x\in W_s(f+vh)$. Otherwise subtraction would give $x\in W_s(h)$. Fubini applied on each unit cube shows that $|W_s(f+vh)|=0$ for almost every $v$. The uniform probability on the segment $[0,h]$ proves prevalence. This proof works for every $p<q$, including the small space at $q=\infty$.

\section{Prevalent failure of the wavelet condition}\label{sec:empty}

\subsection{A test on dyadic subcubes}
Fix a wavelet type $\varepsilon_0$. For $\lambda\in\Lambda_j$ and $L\ge0$, write
\[
 \Lambda_{j+L}^{(\varepsilon_0)}(\lambda)=
 \{\lambda'\in\Lambda_{j+L}^{(\varepsilon_0)}:\lambda'\subset\lambda\}.
\]
Each of the $2^{dL}$ dyadic subcubes of $\lambda$ of side $2^{-j-L}$ contributes exactly one index to this set. For every $x\in\lambda$, the quantity in \eqref{W} dominates
\begin{equation}\label{test}
 B_L(f,\lambda)=2^{-La}\|u\|_{\ell^p(\Lambda_{j+L}^{(\varepsilon_0)}(\lambda))}.
\end{equation}

\begin{lem}\label{signs}
Let $A=C_p M2^{sL}$, where $C_p>4^{1/p}$ and $M>0$. Add independent fair signs times $A$ to the normalized coefficients in $\Lambda_{j+L}^{(\varepsilon_0)}(\lambda)$. For every choice of the initial coefficients the probability that the resulting test \eqref{test} is at most $M$ is at most $\exp(-c2^{dL})$ for a numerical constant $c>0$.
\end{lem}
\begin{proof}
For every real $v$, at least one of $|v+A|$, $|v-A|$ is at least $A$. Let $Z$ count the resulting moduli at least $A$. For $\tau=\log 3$, independence and the exponential Markov inequality give
\[
 \Prob(Z\le 2^{dL}/4)
 \le e^{\tau 2^{dL}/4}\bigl(\tfrac{1+e^{-\tau}}2\bigr)^{2^{dL}}
 =\bigl(3^{1/4}\tfrac23\bigr)^{2^{dL}}.
\]
The base is strictly less than one. If $Z>2^{dL}/4$, the test exceeds $2^{-La}A(2^{dL}/4)^{1/p}>M$.
\end{proof}

All random signs below are independent. If the tested cubes at a fixed scale cover a region of volume $V$ and have disjoint interiors, the perturbation costs exactly $A V^{1/p}$ in the corresponding term of \eqref{bes}. All tests are performed in one unit cube $U$ at a time. Countable intersections then suffice.

\subsection{Finite $q$, including the threshold}
For $n\ge1$ set $N_n=2^n$. Write $n=2^r+l$ with $0\le l<2^r$. Let $\Sigma_n$ be strip number $l$, numbered from zero, in the partition of $U$ into $2^r$ equal half-open strips. Thus
\[
 |\Sigma_n|=2^{-r}\asymp n^{-1},
\]
and every point belongs to infinitely many $\Sigma_n$. Divide $\Sigma_n$ into $N_n$ equal dyadic substrips $\Sigma_{n,i}$, $0\le i<N_n$. Assign to $\Sigma_{n,i}$ the scale $j_{n,i}=N_n+i$. For all large $n$ these strips are unions of cubes of the assigned scale.

Choose $L_n=\lceil d^{-1}\log_2(CN_n)\rceil$, with $C\ge1$ to be fixed, and $M_n=\log(n+2)$. Apply Lemma~\ref{signs} to every assigned cube in $\Sigma_{n,i}$ with depth $L_n$ and target $M_n$. The intervals of fine scales
$[N_n+L_n,2N_n-1+L_n]$ are pairwise disjoint because $L_n$ is nondecreasing. By \eqref{bes} the $\ell^q$ norm of the costs at stage $n$ is bounded by
\begin{equation}\label{balance}
 C' M_n |\Sigma_n|^{1/p}N_n^{s/d+1/q-1/p}.
\end{equation}
For $s\le s_c$, the sum of the $q$-th powers is bounded by a constant times
\[
 \sum_n\log^q(n+2)n^{-q/p}<\infty.
\]
The tails tend to zero uniformly in the signs, so the law is compactly supported. The sweep by strips is needed at equality, where the power of $N_n$ vanishes.

Fix $f\in\cB$. At most $N_n 2^{2dN_n}$ cubes are tested. The probability that at least one test of $f$ plus the perturbation fails to exceed $M_n$ is bounded by
\[
 N_n2^{2dN_n}\exp(-c C N_n).
\]
Choose $cC>2d\log 2+1$. The series converges. By Borel--Cantelli, almost surely every test at every sufficiently large stage exceeds $M_n$. The covering property of the $\Sigma_n$ then gives $\cW=\infty$ simultaneously throughout $U$. This proves the finite $q$ assertion of part~2.

\subsection{Infinite $q$}
Retain $\Sigma_n$ and $N_n$, but use the entire strip $\Sigma_n$ at every scale $N_n\le j<2N_n$. Fix $L$ so large that $c2^{dL}>2d\log2+1$. Use $M_n=n^{1/(2p)}$ and the perturbations of Lemma~\ref{signs}. At each active scale the cost is bounded by
\[
 C_p2^{sL}M_n |\Sigma_n|^{1/p}\lesssim_{s,L,p} n^{-1/(2p)}.
\]
There is no factor for the number of scales in the supremum norm. The tails vanish uniformly, giving a compactly supported law even in $b_{p,\infty}^s$.

If some $x\in \Sigma_n$ survives with all its tests at most $M_n$, the corresponding chain of $N_n$ cubes survives. For a fixed terminal cube, the tests on that chain concern distinct fine scales, and are independent. The probability that any such chain survives is at most
\[
 2^{2dN_n}\exp(-c2^{dL}N_n).
\]
This bound is summable. As before, every point is tested in infinitely many stages. This proves part~2, with no restriction on $s>0$ when $q=\infty$.

\section{Restoring local approximation above the threshold}\label{sec:restore}

For the remainder of the proof assume $q<\infty$ and $s>s_c$. Fix $0<t<\eta<d$. We write $\gamma=\gamma_p$. Constants below may depend on the fixed parameters but are uniform in the scale indices.

\subsection{Choice of the spatial set}

Choose a large integer $B$. In the unit cube retain $B_*$ dyadic subcubes of side $2^{-B}$, separated from each other and the boundary by at least $2^{-B}$, leaving a central open cube of fixed positive side unused. Repeat by similarities, using closed cubes. We may take $B_*\ge c_d2^{Bd}$ and choose $B,B_*$ so that
\[
 \eta<D=\frac{\log_2 B_*}{B}<d .
\]
Let $K$ be the resulting compact set. Its rank $n$ cylinders $\cQ_n$ are the intersections of $K$ with the retained cubes of side $2^{-Bn}$. They are relatively clopen in $K$. From here on $Q$ denotes a cylinder and $\widehat Q$ its defining cube, which need not be dyadic after translation. The uniform measure $\mu$ assigns mass $B_*^{-n}$ to each. A ball of radius between $2^{-B(n+1)}$ and $2^{-Bn}$ meets at most a bounded number of rank $n$ cylinders. Thus
\[
 \mu(B(x,r))\lesssim r^D.
\]
For $\alpha>0$ and a finite positive Borel measure $\zeta$ on $\R^d$, write
\[
 I_\alpha(\zeta):=\iint |x-z|^{-\alpha}\dd\zeta(x)\dd\zeta(z).
\]
Summing over dyadic annuli gives $I_\alpha(\mu)<\infty$ for $0<\alpha<D$. Also $K$ is covered by $O(2^{kD})$ balls of radius $2^{-k}$.

Let $y$ be uniform in $[0,1]^d$. Write $K_y=K+y$ and $\mu_y$ for the translated measure. For fixed $y$, we retain the notation $\cQ_n$ for the family of translated cylinders of rank $n$. We translate the geometric set and place all coefficients on the original wavelet grid. This avoids any assumption of exact covariance of the individual dyadic leaders.

\begin{prop}\label{restore}
Fix $0<t<\eta<d$, $q<\infty$ and $s>s_c$, and choose $K$ as above with $\eta<D<d$. There is a compactly supported law of pairs $(y,g_y)$ with the above marginal for $y$ and $g_y\in\cB$ such that, for every fixed $f\in\cB$, for almost every $y$ and almost every subsequent coefficient draw, there is a probability $\nu$ supported on a compact $F\subset K_y$ with
\begin{equation}\label{target}
 I_\eta(\nu)<\infty,\qquad \sup_{x\in F}T(f+g_y,x)<\infty .
\end{equation}
\end{prop}

For $q\le p$, take $g_y=0$. By \eqref{integrated} and Fubini,
\[
 \int_{[0,1]^d}\mu_y\{x:T(f,x)=\infty\}\dd y
 =\int_K\int_{[0,1]^d}\one_{\{T(f,z+y)=\infty\}}\dd y\,\dd\mu(z)=0 .
\]
For almost every $y$, some closed set
\[
 F=K_y\cap\{x:T(f,x)\le M_0\}
\]
has positive $\mu_y$-measure, since each $E_j(f,\cdot)$ is continuous. The normalized restriction of $\mu_y$ to $F$ has finite $\eta$-energy, bounded by $I_\eta(\mu_y)/\mu_y(F)^2$. This proves Proposition~\ref{restore} in this range. For the rest of Section~\ref{sec:restore} assume $p<q$.

\subsection{How many coefficients have to be changed?}
Fix $f\in\cB$. All tests in this section are used to analyse the law of the perturbation, never to choose it. Choose $s'\in(0,s)$, $0<r<1$ and $0<\theta<1$ such that
\begin{equation}\label{params}
 1-p/q<\theta r<r<ps'/d .
\end{equation}
This is possible since $1-p/q<\min(1,ps/d)$. We will need both $dr<ps'$ to sum over spatial neighbourhoods and $\theta r>1-p/q$ to sum over scales.

For $k\ge2$, $l\ge0$ and $v\in\cB$, define
\[
 S_{k,l}(v,z)=\|u(v)\|_{\ell^p(\Lambda_k(z,C_0 2^{l-k}))}^p.
\]
For the fixed function $f$, put
\[
 \mathfrak{C}_k(z)=\sum_{l\ge0}2^{dl}
 \one_{\{S_{k,l}(f,z)>2^{(ps'+d)l}\}}.
\]
Here $C_0$ exceeds the radii of the mother wavelet supports about the origin by at least $4+2\sqrt d$. A neighbourhood is called bad if its indicator in the definition of $\mathfrak{C}_k$ is one. The number of indices in that neighbourhood is $O(2^{dl})$. Thus $\mathfrak{C}_k$ bounds, up to a constant, the number of coefficients in all bad neighbourhoods together. By \eqref{bes}, Tonelli's theorem and Markov's inequality,
\[
 \int S_{k,l}(f,z)\dd z\lesssim 2^{dl}e_k^p
\]
and
\[
 |\{z:S_{k,l}(f,z)>2^{(ps'+d)l}\}|\lesssim 2^{-ps'l}e_k^p.
\]
Subadditivity of the power $r$ gives
\begin{equation}\label{cost}
 \int_{\R^d} \mathfrak{C}_k(z)^r\dd z
 \lesssim \sum_{l\ge0}2^{(dr-ps')l}e_k^p
 \lesssim e_k^p.
\end{equation}
For $x\in K_y$, let $z_k(x)$ be the centre of its rank $\lceil k/B\rceil$ cylinder's cube. In particular
\[
 |z_k(x)-x|\le\sqrt d\,2^{-k}.
\]
Put
\[
 Z_k(x)=\bigl(k^{-\theta}\log(k+2)\, \mathfrak{C}_k(z_k(x))\bigr)^r .
\]
These functions are constant on the indicated cylinders. Their centres depend on $y$ by translation. Integrating first in $y$ for each point of the original Cantor set and applying \eqref{cost} yields
\[
 \int_{[0,1]^d}\int_{K_y}\sum_{k\ge2} Z_k(x)\dd\mu_y(x)\dd y
 \lesssim \sum_{k\ge2} k^{-\theta r}\log^r(k+2)e_k^p<\infty.
\]
Indeed, the last series converges by H\"older's inequality with exponents $q/p$ and $q/(q-p)$, since $\theta rq/(q-p)>1$.

Fix a translation for which the series is finite $\mu_y$-almost everywhere. For $h\ge2$ put
\[
 F_h=\{x\in K_y:\ \sum_{k\ge h} Z_k(x)\le1\}.
\]
Continuity of the partial sums on $K_y$ makes $F_h$ compact. These sets increase and $\mu_y(F_h)\to1$. If $x\in F_h$, then for every $n\ge h$,
\begin{equation}\label{budget}
 \sum_{k=h}^n \mathfrak{C}_k(z_k(x))\log(k+2)
 \le n^\theta\sum_{k=h}^n Z_k(x)^{1/r}\le n^\theta .
\end{equation}
Here $Z_k(x)^{1/r}\le Z_k(x)$ because $Z_k(x)\le1$ and $r<1$. In particular $\mathfrak{C}_k(z_k(x))\le k$. The compact sets $F_h$ are fixed before we draw the coefficients. This will allow us to use a genuine martingale without removing mass at later stages.

\subsection{Distribution of the coefficients}

Choose integers
\[
 \kappa_1>2+(s'+d/p)/d,\qquad
 \kappa_2>\max(2, \kappa_1/s'+1),\qquad \kappa_3>\kappa_2 d+3 .
\]
For each wavelet index $\lambda$ at scale $k\ge2$, draw a random variable $X_\lambda$. These variables are mutually independent and independent of $y$. With probability $1-k^{-\kappa_3}$ take zero, and otherwise draw an integer uniformly from $[-k^{\kappa_1},k^{\kappa_1}]$. Define the normalized coefficients of $g_y$ by
\[
 u_\lambda(g_y)=
 X_\lambda\one_{\{\dist(z_\lambda,K_y)\le 4k^{\kappa_2}2^{-k}\}},
 \qquad \lambda\in\Lambda_k^{(\varepsilon)},\quad k\ge2,
\]
and put the remaining coefficients, including the scaling coefficients, equal to zero. The covering estimate for $K_y$ shows that there are at most $Ck^{\kappa_2 d}2^{Dk}$ active variables at level $k$. Hence
\begin{equation}\label{tails}
 2^{-kd/p}\|u_k(g_y)\|_{\ell^p}
 \lesssim k^{\kappa_1+\kappa_2 d/p}2^{-(d-D)k/p}.
\end{equation}
The tails are uniformly summable in $B_{p,1}^s$. At every finite depth all possible indices belong to a finite set independent of $y$, and each coefficient takes finitely many values. The realizations therefore have compact closure in $\cB$. Each coordinate is Borel in $y$ and the draws, so the sum is measurable. In particular this law is independent of $f$.

\subsection{Local success probabilities}

Fix $h$ sufficiently large and $x\in F_h$. For $k\ge h$ write $z=z_k(x)$. If there is a bad neighbourhood at scale $k$, let $l_*$ be its largest index and set
\[
 \mathcal I_k(x)=\Lambda_k(z,C_0 2^{l_*-k}).
\]
Otherwise put $\mathcal I_k(x)=\varnothing$. In the former case $2^{dl_*}\le \mathfrak{C}_k(z)\le k$, whence $\#\mathcal I_k(x)\lesssim \mathfrak{C}_k(z)$,
\[
 |u_\lambda(f)|\le 2^{(s'+d/p)(l_*+1)}
 \lesssim k^{(s'+d/p)/d}\quad(\lambda\in \mathcal I_k(x)).
\]
The second bound uses the good neighbourhood of index $l_*+1$.

In either case, set
\[
 \mathcal J_k(x)=\Lambda_k(z,k^{\kappa_2}2^{-k}).
\]
Since $C_0 2^{l_*}\le C_0 k^{1/d}<k^{\kappa_2}$ for large $k$ whenever $l_*$ exists, $\mathcal I_k(x)\subset \mathcal J_k(x)$ for all sufficiently large $h$. All variables indexed by $\mathcal J_k(x)$ are active because $|z-x|\le\sqrt d\,2^{-k}$. Define the event $\mathcal G_k(x)$ by the requirements
\[
 X_\lambda=
 \begin{cases}
 -\operatorname{round}(u_\lambda(f))&\text{if }\lambda\in \mathcal I_k(x)\\
 0&\text{if }\lambda\in \mathcal J_k(x)\setminus \mathcal I_k(x)
 \end{cases}.
\]
Here $\operatorname{round}$ rounds to the nearest integer, breaking ties by a fixed rule. These values lie in the range of the draw by our choice of $\kappa_1$. Both the event and its probability $\mathfrak{p}_k(x)$ are constant on rank $\lceil k/B\rceil$ cylinders restricted to $F_h$.

Each value required on $\mathcal I_k$ has probability at least $k^{-\kappa_3}/(2k^{\kappa_1}+1)$, and a zero elsewhere has probability at least $1-k^{-\kappa_3}$. Independence and $\log(1-v)\ge-2v$ for $0\le v\le1/2$ yield
\[
 \begin{split}
 \mathfrak{p}_k(x)&\ge
 \bigl(\tfrac{k^{-\kappa_3}}{2k^{\kappa_1}+1}\bigr)^{\#\mathcal I_k(x)}
 (1-k^{-\kappa_3})^{Ck^{\kappa_2 d}}\\
 &\ge\exp\{-C \mathfrak{C}_k(z)\log(k+2)-C k^{-2}\}.
 \end{split}
\]
Since scales are independent, \eqref{budget} gives
\begin{equation}\label{P}
 \mathfrak{p}_{h,n}(x):=\prod_{k=h}^n\mathfrak{p}_k(x)\ge\exp(-C_1n^\theta),
 \qquad n\ge h,\quad x\in F_h ,
\end{equation}
with a constant independent of $h$. The probability of success may tend to zero. The important feature of \eqref{P} is the sublinear exponent.

\subsection{Approximation on the set of successful points}

Write $v=f+g_y$. If all tests from $h$ onwards succeed at $x\in F_h$, then
\begin{equation}\label{local}
 S_{k,l}(v,z_k(x))\lesssim 2^{(ps'+d)l}
 \qquad (l\ge0,\ k\ge h).
\end{equation}
Indeed, in a bad neighbourhood all residual coefficients have modulus at most $1/2$. In a good neighbourhood, rounding on $\mathcal I_k$ cannot increase a modulus since zero is among the possible integer approximants. Coefficients in $\mathcal J_k\setminus \mathcal I_k$ are unchanged. If the neighbourhood extends beyond $\mathcal J_k$, the additional $\ell^p$ norm there is at most $C2^{dl/p}k^{\kappa_1}$. In this case $C_0 2^l>k^{\kappa_2}$, so that $k^{\kappa_1}\lesssim 2^{s'l}$. This proves \eqref{local}.

For $k\ge j\ge h$, all wavelets meeting $B(x,2^{-j})$ are covered by \eqref{local} with $l=k-j$. Bounded overlap gives
\[
 \|v_k\|_{L^p(B(x,2^{-j}))}
 \lesssim 2^{-ka}2^{(s'+d/p)(k-j)}
 =2^{-ja}2^{-(s-s')(k-j)} .
\]
The sum is at most $C2^{-ja}$. For $h\le k<j$ use \eqref{local} with $l=0$ to obtain
\[
 \|\nabla^m v_k\|_{L^\infty(B(x,2^{-j}))}\lesssim 2^{k(m-s)}.
\]
The Taylor remainders of order $m-1$ thus have total local $L^p$ norm at most
\[
 C2^{-j(m+d/p)}\sum_{k=h}^{j-1}2^{k(m-s)}
 \lesssim 2^{-ja}.
\]
The earlier scales and the scaling part are $C^m$ near the compact set. The first finitely many radii are controlled by the global $L^p$ norm. In particular we have the uniform bound
\begin{equation}\label{regular}
 \sup_{x\in F_h:\ \forall k\ge h,\ \mathcal G_k(x)} T(v,x)<\infty .
\end{equation}

\subsection{A measure-valued martingale}

We now complete the proof of Proposition~\ref{restore} by constructing a random measure supported on the set of successful points. We condition on $y$ as above. For each sufficiently large $h$ with $\mu_y(F_h)\ge1/2$, put $\sigma_h=\mu_y|_{F_h}/\mu_y(F_h)$ and define
\[
 W_{h,n}(x)=\prod_{k=h}^n\frac{\one_{\mathcal G_k(x)}}{\mathfrak{p}_k(x)},
 \qquad \dd\nu_{h,n}=W_{h,n}\dd\sigma_h.
\]
All expectations in this proof are conditional on the fixed translation. Use the filtration generated by the variables at scales $h,\ldots,n$. We have
\[
 \E(W_{h,n+1}(x)\mid\mathcal F_n)=W_{h,n}(x)
\]
by independence. In particular $M_{h,n}=\nu_{h,n}(K_y)$ is a positive martingale of mean one.

Fix distinct $x,z\in F_h$ and let $\varrho=|x-z|$. The tests at level $k$ use disjoint sets of variables if $\varrho>C_2 k^{\kappa_2}2^{-k}$, with $C_2$ fixed. Let $k_{\varrho}$ be the last integer $k\ge2$ for which this inequality fails, or zero if there is none. Since $k^{\kappa_2}\le C_{\kappa_2}2^{k/2}$,
\[
 k_{\varrho}\le C_3+2\log_2^+(1/\varrho).
\]
At each scale the ratio of the joint success probability to the product of the marginal probabilities is at most $1/\mathfrak{p}_k(x)$, since the intersection is contained in $\mathcal G_k(z)$. Beyond $k_{\varrho}$ the ratio is one. Multiplying over the scales and applying \eqref{P} up to $\min(n,k_{\varrho})$, we obtain
\begin{equation}\label{kernel}
 \E[W_{h,n}(x)W_{h,n}(z)]
 \le 1+\one_{\{k_{\varrho}\ge h\}}\exp(C_1k_{\varrho}^\theta).
\end{equation}
For any $0<\epsilon<D-\eta$ the right-hand side is at most $C_\epsilon(1+\varrho^{-\epsilon})$, since $\theta<1$. The diagonal is negligible for $\mu_y\otimes\mu_y$. As $\sigma_h\le2\mu_y$, Tonelli's theorem gives
\begin{align}
 \sup_{n\ge h}\E M_{h,n}^2
 &\le1+4\iint \one_{\{k_{|x-z|}\ge h\}}
       e^{C_1k_{|x-z|}^\theta}\dd\mu_y(x)\dd\mu_y(z)
   =:1+\epsilon_h,\label{mass}\\
 \sup_{n\ge h}\E I_\eta(\nu_{h,n})
 &\le C_\epsilon(1+I_{\eta+\epsilon}(\mu_y))<\infty.\label{energy}
\end{align}
Dominated convergence gives $\epsilon_h\to0$, since $k_{\varrho}$ is finite for every $\varrho>0$.

For every cylinder its mass is a martingale bounded in $L^2$ by \eqref{mass}. Almost surely all cylinder masses converge at once. The limits are consistent and define a finite measure $\nu_h$, with weak convergence since functions constant on cylinders are uniformly dense in the continuous functions. For every fixed scale the success set in $F_h$ is closed in $F_h$, being a union of finitely many relative cylinders. All subsequent measures are carried by it. Thus the limit is carried by the intersection of the success sets. Lower semicontinuity of energy, obtained by truncating the kernel, and Fatou's lemma applied to \eqref{energy} give $I_\eta(\nu_h)<\infty$ almost surely.

By $L^2$ convergence of the mass and Cauchy--Schwarz,
\[
 1=(\E\nu_h(K_y))^2
 \le \Prob\{\nu_h(K_y)>0\}\,\E[\nu_h(K_y)^2]
 \le \Prob\{\nu_h(K_y)>0\}(1+\epsilon_h).
\]
It follows that with probability one some $h$ gives positive mass, since the probability of the union is at least the supremum of $1/(1+\epsilon_h)$. No independence in $h$ is required. Normalize the first such measure. Its support is contained in the compact success set, so \eqref{regular} proves \eqref{target}. For fixed $y$ the selection is measurable in the coefficient draws by the countable cylinder limits. Only the successful measure, not the law of the perturbation, depends on $f$.\hfill$\square$

\section{Independent labels on a set of finite energy}\label{sec:labels}

We return to all $q<\infty$ with $s>s_c$, taking $g_y=0$ and omitting the coefficient draws when $q\le p$. The next step must preserve all logarithmic rates on a single event. A countable intersection over rational rates would not suffice. For every cylinder $Q$ of rank $n_i=2^i$, $i\ge1$, draw a fair bit $\xi_Q$. All bits are mutually independent and independent of $y$ and of any coefficient draws. Write $\xi_i(x)$ for the bit of the rank $n_i$ cylinder containing $x$.

\begin{lem}\label{partition}
Let $\nu$ be a probability on $K_y$ with $I_\eta(\nu)<\infty$, fixed before the bits are drawn. Almost surely there are an integer $J$ and a finite constant $C$ such that, for every infinite binary sequence $\omega$, there exists a probability $\sigma_\omega$ satisfying
\[
 \supp\sigma_\omega\subset
 \supp\nu\cap\{x:\xi_i(x)=\omega_i\text{ for all } i\ge J\},
 \qquad I_t(\sigma_\omega)\le C .
\]
\end{lem}

\begin{proof}
For $1\le J\le N$ and a word $\omega=(\omega_J,\ldots,\omega_N)$, write
\[
 \dd\pi_{J,N}^\omega=
 2^{N-J+1}\prod_{i=J}^N\one_{\{\xi_i=\omega_i\}}\dd\nu,
\]
\[
 \Delta_{J,N}^\omega=\pi_{J,N}^\omega-\pi_{J,N-1}^{\omega^-},
\]
where $\omega^-$ is obtained by deleting the last bit and $\pi_{J,J-1}=\nu$. For a signed measure $\zeta$ let $V_l(\zeta)=(\zeta(Q'))_{Q'\in\cQ_l}$, using the translated cylinders. Rank zero consists of the root alone.

Condition on all labels before $N$ and write $\pi=\pi_{J,N-1}^{\omega^-}$. For $l\le n_N$,
\[
 \Delta_{J,N}^\omega(Q')=
 \sum_{\substack{Q\in\cQ_{n_N}\\Q\subset Q'}}
 (2\one_{\{\xi_Q=\omega_N\}}-1)\pi(Q).
\]
The factors in parentheses are independent, centred and have variance one. The sum of the conditional variances over all $Q'$ is exactly $\sum_{Q\in\cQ_{n_N}}\pi(Q)^2$. The bound
\[
 \sum_{Q\in\cQ_j}\nu(Q)^2
 \le (\sqrt d\,2^{-Bj})^\eta I_\eta(\nu),
\]
follows by restricting the energy integral to pairs in a common rank $j$ cylinder. Since $\pi\le2^{N-J}\nu$, we have
\begin{equation}\label{vec}
 \E\|V_l(\Delta_{J,N}^\omega)\|_2^2
 \le C4^N 2^{-B\eta n_N}I_\eta(\nu),\qquad 0\le l\le n_N .
\end{equation}
In particular there is no factor equal to the number of rank $l$ cylinders.

Set
\[
 \delta_N=\max_{J,\omega,\,0\le l\le n_N}\|V_l(\Delta_{J,N}^\omega)\|_2.
\]
There are fewer than $2^{N+1}$ pairs $(J,\omega)$. Bounding the square of the maximum by the sum of the squares gives
\[
 \E[(\delta_N)^2]\le C(n_N+1)8^N 2^{-B\eta n_N} I_\eta(\nu).
\]
Fix $t<\eta_0<\eta$. Cauchy--Schwarz yields
\[
 \E\sum_{N\ge1}2^{B \eta_0 n_N/2}\delta_N
 \le C I_\eta(\nu)^{1/2}
 \sum_{N\ge1}\sqrt{n_N+1}\,2^{3N/2}2^{-B(\eta-\eta_0)n_N/2}<\infty.
\]
Write $\Xi$ for the random series on the left before taking expectations. On the event $\Xi<\infty$ choose $J$ so large that $\sum_{N\ge J}\delta_N<1/2$. Taking $l=0$ shows that all subsequent masses lie between $1/2$ and $3/2$, for all words at once. For fixed $l$ the vectors of masses converge along every branch, uniformly in the branch, since $n_N\ge l$ eventually. The consistent cylinder masses give weak limits $\pi^\omega$. The support constraints pass to the limits since they are closed.

For the energy estimate let $i(l)$ be the first $N\ge J$ with $n_N\ge l$. Before this step the density relative to $\nu$ is at most $2^{i(l)-J}\le2(l+1)$. The triangle inequality gives
\[
 \begin{split}
 \|V_l(\pi^\omega)\|_2
 &\le C(l+1)2^{-B\eta l/2}I_\eta(\nu)^{1/2}
       +\sum_{N\ge i(l)}\delta_N\\
 &\le C(l+1)2^{-B\eta l/2}I_\eta(\nu)^{1/2}+\Xi 2^{-B \eta_0 l/2}.
 \end{split}
\]
Points with last common ancestor of rank $l$ are at distance at least $2^{-B(l+1)}$. Summing over the rank of the last common ancestor gives
\[
 I_t(\zeta)\le C_{B,t}\sum_{l\ge0}2^{Btl}\|V_l(\zeta)\|_2^2
\]
for positive measures on $K_y$, allowing infinite energy on the diagonal. Indeed the kernel is bounded by the sum of $C_{B,t}2^{Btl}$ over common ancestors. The right-hand side is uniformly finite for $\pi^\omega$ by the preceding estimate and $t<\eta_0<\eta$. Normalizing the mass increases energy by at most a factor four. The event used in the proof is defined by a countable family of random variables before any infinite word is selected.
\end{proof}

\section{Wavelet packets with prescribed logarithmic losses}\label{sec:packet}

We construct a function $\Phi_y$ from $y$ and the labels alone. In particular its coefficients are chosen without knowledge of the measure obtained in Proposition~\ref{restore}. Put
\[
 j_i=B2^i,\qquad
 w_j(\beta)=\log(j+2)+(j+1)^\beta,\qquad
 \bar\xi_i(x)=\frac{1}{i}\sum_{l=1}^i\xi_l(x).
\]
The frequency $\bar\xi_i$ of ones among the first $i$ labels is constant on each cylinder $Q$ of rank $2^i$. We denote this common value by $\bar\xi_i(Q)$. As before, $\widehat Q$ denotes the corresponding translated cube. Choose $\chi>0$ such that
\begin{equation}\label{gaps}
 \chi<1/2,\qquad s\chi<(d-D)/p .
\end{equation}
For $j=j_i$ we use scales in $[j+C_4,j+\chi j]$, where $C_4$ is a fixed integer. We omit finitely many initial indices. The intervals are pairwise disjoint, and the number of scales available in each is comparable to $j$.

\subsection{Construction of a single packet}
In the central gap of $\widehat Q$, choose a dyadic cube $\lambda_Q\in\Lambda_{j+C_5}$ at distance at least $c_{\rm gap}2^{-j}$ from $K_y$ and from the boundary of $\widehat Q$. This is possible for a fixed sufficiently large $C_5$ and a fixed $c_{\rm gap}>0$. Select the lexicographically first admissible cube at that scale, with fixed margins inside the gap. These are Borel conditions on $y$. All chosen wavelet supports and their associated dyadic cubes will lie in $\lambda_Q$.

Let $N\asymp j$ be the number of scales used, the same for every $Q$ at this stage. Given $B_Q>0$, we construct a packet $\Phi_Q$ with
\begin{align}
 \|b_k(\Phi_Q)\|_{\ell^p}&=B_Q\quad\text{at each selected scale},\label{pk1}\\
 \|\Phi_Q\|_p&\lesssim B_Q N^\gamma, \label{pk2}\\
 \inf_{P\in\cP_{m-1}}\|v-P\|_{L^p(\lambda_Q)}
 &\gtrsim B_Q N^\gamma .\label{pk3}
\end{align}
The last estimate holds for every $v\in L^p$ having the prescribed coefficients, regardless of its other coefficients.

Suppose first that $1\le p\le2$. We choose wavelets with pairwise disjoint supports, using a single type $\varepsilon_0$ and spacing the selected scales $L_0$ levels apart. Indeed, if $z$ is the dyadic centre of $\lambda_Q$, the functions
$\psi^{(\varepsilon_0)}(2^k(\cdot-z)-\ell_0 \mathbf{e}_1)$, with $\mathbf{e}_1$ the first coordinate vector and $\ell_0$ a sufficiently large integer, have supports and associated cubes in annuli about $z$ of radii $r_- 2^{-k},r_+ 2^{-k}$, where $0<r_-<r_+$. Choose $2^{-L_0}r_+<r_-$ and then $C_4$ sufficiently large for containment and integer translations. Set $|b_\lambda|=B_Q$. Disjointness gives \eqref{pk2}. To obtain \eqref{pk3}, sum the $p$-th powers of $|b_\lambda|\lesssim\|v-P\|_{L^p(\supp\psi_\lambda)}$, also valid for $p=1$.

When $2<p<\infty$, we use a different construction based on orthogonality.
At each consecutive scale $k$ we use one wavelet type and all translations in a fixed interior portion of $\lambda_Q$, so that their number satisfies $M_k\asymp |\lambda_Q|2^{kd}$. Put $|b_\lambda|=B_Q M_k^{-1/p}$. The orthonormal coefficients have modulus $2^{kd(1/p-1/2)}|b_\lambda|$, hence their squared sum at a single scale is
\[
 B_Q^2 M_k^{1-2/p}2^{kd(2/p-1)}
 \asymp B_Q^2 |\lambda_Q|^{1-2/p}.
\]
Bessel's inequality applied to $(v-P)\one_{\lambda_Q}$ and H\"older's inequality yield
\[
 B_Q\sqrt N |\lambda_Q|^{1/2-1/p}
 \lesssim\|v-P\|_{L^2(\lambda_Q)}
 \le |\lambda_Q|^{1/2-1/p}\|v-P\|_{L^p(\lambda_Q)}.
\]
For \eqref{pk2}, write $\Phi_{Q,k}^{+}$ for the sum at one scale with all signs positive. Bounded overlap gives $|\Phi_{Q,k}^{+}|\lesssim B_Q|\lambda_Q|^{-1/p}\one_{\lambda_Q}$. Multiply each $\Phi_{Q,k}^{+}$ by an independent fair sign $\vartheta_k$. For $\tau>0$ and real $a_k$ with $\sum_k a_k^2>0$, the exponential Markov inequality and $\cosh z\le e^{z^2/2}$ give
\[
 \Prob\{|\textstyle\sum\vartheta_k a_k|>\tau\}
 \le2\exp(-\tau^2/(2\textstyle\sum a_k^2)).
\]
Integration against $p\tau^{p-1}\dd\tau$ over $(0,\infty)$, followed by spatial integration, gives
\[
 \E\|\textstyle\sum_k\vartheta_k \Phi_{Q,k}^{+}\|_p^p
 \lesssim_p\int(\textstyle\sum_k|\Phi_{Q,k}^{+}|^2)^{p/2}
 \lesssim B_Q^p N^{p/2}.
\]
Select the first sign vector minimizing the norm among the finitely many choices. This choice is Borel and does not introduce additional randomness into the final law.

\subsection{All-scale estimates}

For $j=j_i$, set
\[
 B_Q=2^{-ja}N^{-\gamma}w_j(\gamma\bar\xi_i(Q)),\qquad
 \Phi^{[i]}=\sum_{Q\in\cQ_{2^i}}\Phi_Q,\qquad \Phi_y=\sum_i \Phi^{[i]} .
\]
Thus $B_Q\lesssim2^{-ja}$. At an active scale $k$, the cost in \eqref{bes} is at most
\[
 C2^{ks}2^{Dj/p}2^{-ja}\le C2^{-j((d-D)/p-s\chi)}.
\]
By \eqref{gaps} the tails are uniformly summable in $B_{p,1}^s$, even after multiplication by the number of scales in a block. Up to any finite depth only finitely many dyadic cubes and coefficient choices are possible. The function $\Phi_y$ is Borel in the translation and labels and its law is compactly supported.

Fix $x\in K_y$. A coefficient of block $i$ enters \eqref{W} at level $l$ only if $l\le j_i+C_6$, by the distance from the associated cubes to $K_y$. With $j=j_i$, at most $C2^{d(j-l)_+}$ cubes $\widehat Q$ can contribute. Only one block is active at a given fine scale. Hence \eqref{pk1} bounds the expression at level $l$ in \eqref{W} by a constant times $2^{la}2^{d(j-l)_+/p}2^{-ja}\lesssim1$, so
\[
 \sup_{x\in K_y}\cW(\Phi_y,x)<\infty.
\]
Also $\lambda_Q\subset B(x,2^{-j+C_7})$ when $x$ belongs to $Q$, with $C_7$ a fixed integer. Applying \eqref{pk3} to the full function $\Phi_y$ gives
\begin{equation}\label{lower}
 E_{j_i-C_7}(\Phi_y,x)\gtrsim w_{j_i}(\gamma\bar\xi_i(x)).
\end{equation}

To bound the errors at all intermediate radii, use disjointness within a block and \eqref{pk2}. Enlarging $C_6$ if needed, we have for $l\le j+C_6$
\begin{equation}\label{upper}
 2^{la}\|\Phi^{[i]}\|_{L^p(B(x,2^{-l}))}
 \lesssim 2^{-s(j-l)_+}
 \max_{\substack{Q\in\cQ_{2^i}\\ \widehat Q\cap B(x,2^{-l})\ne\varnothing}} w_j(\gamma\bar\xi_i(Q)).
\end{equation}
For $l>j+C_6$ the left-hand side is zero. For $l<3j/4$ the right-hand side is at most $C2^{-sj/4}(j+2)^\gamma$, summable over the blocks. If $3j/4\le l\le j+C_6$ and $i$ is large, every cylinder $Q$ for which $\widehat Q$ meets the ball shares the rank $2^{i-1}$ ancestor of $x$. Indeed, different ancestors are separated by at least $2^{-j/2}$. Consequently
\[
 |\bar\xi_i(Q)-\bar\xi_i(x)|\le 1/i .
\]
Since $\log(j_i+1)/i$ is bounded,
\[
 w_j(\gamma\bar\xi_i(Q))\lesssim w_j(\gamma\bar\xi_i(x)).
\]
For fixed $l$ only a bounded number of blocks fall into this last range.

For $\beta\in[0,\gamma]$ use the sequence
\[
 \omega_i(\beta)=\lfloor i\beta/\gamma\rfloor
             -\lfloor(i-1)\beta/\gamma\rfloor .
\]
If the labels of $x$ agree with these bits from $J$ onwards, then
\[
 |\gamma\bar\xi_i(x)-\beta|\le\gamma J/i\qquad (i\ge J).
\]
In particular $w_{j_i}(\gamma\bar\xi_i(x))\asymp_J w_{j_i}(\beta)$, uniformly in $\beta$. The use of averages rather than the binary expansion of $\beta$ allows arbitrary errors in the first $J-1$ bits. Summing \eqref{upper}, using the zero polynomial for the upper estimate and \eqref{lower} for the lower estimate, we find
\begin{equation}\label{both}
 E_l(\Phi_y,x)\le C(J) w_l(\beta)\quad(l\ge0),\qquad
 E_{j_i-C_7}(\Phi_y,x)\ge \underline{C}(J) w_{j_i}(\beta)\quad(i\ge J+n_*),
\end{equation}
where $n_*$ is a fixed nonnegative integer. Here $w_j(\beta)\lesssim w_l(\beta)$ for $l\ge3j/4$, and the finitely many initial blocks are absorbed in $C(J)$. The term $\log(j+2)$ forces divergence even when $\beta=0$.

\begin{cor}\label{fixedloss}
For every fixed $x$, both inclusions in \eqref{chain} are strict.
Prevalently in $H_p^s(x)$,
\[
 \limsup_{j\to\infty}(1+j)^{-\gamma_p}E_j(f,x)>0.
\]
In particular $x\in\cD_s(f)$ and $\beta_s(f,x)=\gamma_p$.
The space $H_p^s(x)$ is shy in $\cB$.
\end{cor}
\begin{proof}
Use the preceding construction with all labels equal to one, so
$\bar\xi_i=1$. Choose any point of $K_y$ and translate it
to $x$. By Proposition~\ref{invariance} and \eqref{lower} the
translated function $h$ belongs to $H_p^s(x)$ and satisfies
\[
 \limsup_j (1+j)^{-\gamma_p}E_j(h,x)>0.
\]
The construction uses only $s>0$ and gives $h\in B_{p,1}^s$.
The functions in $H_p^s(x)$ for which the displayed limsup vanishes
form a Borel linear subspace by subadditivity and continuity of each
$E_j(\cdot,x)$. Each line $f+\R h$ meets it at most once.
Uniform measure on $[0,h]$ proves the prevalence assertion and
strictness of the first inclusion.

For the other inclusion, choose one wavelet of a fixed type at each
sufficiently large scale $k$, with parent cube
$\lambda_k(x)+\ell_0 2^{-k}\mathbf{e}_1$, where $\ell_0$ is a fixed large integer
and $\mathbf{e}_1$ is the first coordinate vector. Assign it coefficient
$2^{-ks}(1+k)^{\gamma_p}$ and set all other coefficients to zero.
The resulting function $v$ belongs to $B_{p,1}^s$ by \eqref{bes}.
Its wavelet supports have distances comparable to $2^{-k}$ from
$x$. Taking the zero polynomial gives
\[
 E_j(v,x)\lesssim 2^{ja}\sum_{k\ge j-C}2^{-ka}(1+k)^{\gamma_p}
 \lesssim (1+j)^{\gamma_p},
\]
where the sum is restricted to the chosen scales. Yet at outer
level $j=k-C'$, with $C'$ fixed sufficiently large, the single
term at scale $k$ in \eqref{W} contributes
$2^{-C'a}(1+k)^{\gamma_p}$. Thus $v\notin H_p^s(x)$.
Since $H_p^s(x)$ is a Borel linear subspace of $\cB$, each of its translates meets $[0,v]$ in at most one point. Thus the uniform probability measure on this
segment shows that $H_p^s(x)$ is shy in $\cB$.
\end{proof}

\section{A Borel formulation and completion of the proof}\label{sec:final}

For the fixed choices $t<\eta<D<d$, let $\rho_t$ be the law of $G=g_y+\Phi_y$ on the product space of the uniform translation and the independent draws used in the construction. Its support is compact by the uniform tail estimates. We now construct a Borel subset of the desired set. This will allow Fubini's theorem to be applied without choosing a measurable family of measures indexed by all real $\beta$.

Set $K_*=[0,2]^d$. For positive integers $M,N$ with $j_N>C_7$, let $C_{M,N}$ consist of all triples $(v,\beta,x)\in\cB\times[0,\gamma]\times K_*$ satisfying
\begin{equation}\label{certificate}
 \begin{split}
 \cW(v,x)&\le M,\\
 E_l(v,x)&\le M w_l(\beta) \quad(l\ge0),\\
 E_{j_i-C_7}(v,x)&\ge M^{-1}w_{j_i}(\beta)\quad(i\ge N).
 \end{split}
\end{equation}
This set is closed by the semicontinuity of $\cW$ and continuity of $E_l$ proved in Section~\ref{sec:local}.

Let $\mathcal A_{M,N,t}$ consist of those $v$ for which, for every $\beta\in[0,\gamma]$, there exists a probability $\zeta$ on $K_*$ with $I_t(\zeta)\le M$ supported on the section $C_{M,N}(v,\beta)$. For fixed $\beta$ this condition on $v$ is closed. Indeed, if $v_n\to v$, extract from any sequence of witnessing probabilities a weakly convergent subsequence by compactness of $K_*$. Energy is lower semicontinuous. The product measures $\delta_{(v_n,\beta)}\otimes\zeta_n$ converge along the subsequence to $\delta_{(v,\beta)}\otimes\zeta$, which is still carried by $C_{M,N}$. The intersection of these closed sets over all $\beta$ is closed. Thus
\[
 \mathcal A_t=\bigcup_{M,N}\mathcal A_{M,N,t}
\]
is an $F_\sigma$ set. On the section in \eqref{certificate}, $\beta_s(v,x)=\beta$ and $T(v,x)=\infty$. A probability of finite $t$-energy gives its support Hausdorff dimension at least $t$. Indeed its potential is bounded by some integer on a set of positive mass, giving a mass bound $Cr^t$ on balls centred in this set. Hence
\[
 v\in\mathcal A_t\quad\Longrightarrow\quad
 \mathcal S(v,\beta)\ge t\quad\text{for all }\beta\in[0,\gamma].
\]

\begin{proof}[Proof of Theorem~\ref{main}, part~3]
Fix $f\in\cB$. For almost every $y$ and almost every coefficient draw (if any), Proposition~\ref{restore} gives a probability $\nu$ on a compact set $F$ on which $T(f+g_y,\cdot)$ is uniformly bounded. With these data fixed, apply Lemma~\ref{partition} to the independent labels. Almost surely we obtain, for every sequence $\omega(\beta)$, a measure $\sigma_{\omega(\beta)}$ carried by $F$, with a common bound on its $t$-energy and a common starting index $J$.

By \eqref{necessary}, $\cW(f+g_y,\cdot)$ is uniformly bounded on $F$. On the support of each measure, \eqref{stability} preserves the upper bound in \eqref{both} with an enlarged constant. The lower bound persists with half its constant beyond an index independent of $\beta$, since $\inf_\beta w_{j_i}(\beta)\to\infty$. Thus the same pair $M,N$ works in \eqref{certificate} for all parameters and witnessing measures. We have $f+G\in\mathcal A_t$.

The final event is Borel on the product space. The preceding argument by sections and Fubini's theorem give $\rho_t(\mathcal A_t-f)=1$ for every $f$. The law depends on $t$ and the fixed parameters only. Intersect these prevalent sets over a sequence $t\uparrow d$. This proves part~3.
\end{proof}

\begin{cor}\label{locfull}
In part~3 of Theorem~\ref{main}, a single prevalent set of functions satisfies
\[
 \dim_H\{x\in U\cap\cD_s(f):\beta_s(f,x)=\beta\}=d
\]
for every nonempty open set $U\subset\R^d$ and every $0\le\beta\le\gamma_p$.
\end{cor}
\begin{proof}
The Borel sets constructed in Section~\ref{sec:final} give the dimension bound inside $[0,2]^d$. For any integer $r\ge0$ and $z\in\R^d$, the map $f\mapsto f(z+2^{-r}\cdot)$ is a continuous linear automorphism of $\cB$, by the finite difference norm for inhomogeneous Besov spaces. Its inverse transports transverse probabilities to transverse probabilities for the inverse image. The error at $x$ and scale $j$ for the transformed function is exactly $2^{-rs} E_{j+r}(f,z+2^{-r}x)$, by change of variables. For $W_s$, use Proposition~\ref{invariance} to remove the translation. Under the dyadic dilation, the coefficient on $\lambda\in\Lambda_k^{(\varepsilon)}$ of the dilated function equals the original coefficient on $2^{-r}\lambda$, of the same type. Thus \eqref{W} is preserved up to the factor $2^{-rs}$ and omission of the first $r$ outer levels, which are finite by \eqref{bes}. Intersect over integer $r\ge0$ and rational $z$. Every nonempty open set contains one of the resulting copies of $[0,2]^d$, and similarities preserve Hausdorff dimension.
\end{proof}

\medskip
\noindent\textbf{Competing interests}. The author declares none.

\medskip
\noindent\textbf{Funding Declaration}. No funding was received for conducting this research.

\medskip
\noindent\textbf{Use of AI tools}. OpenAI's ChatGPT (GPT-6.2) assisted with the literature search and the drafting and revision of the manuscript. The author takes full responsibility for the content and mathematical correctness of the manuscript.

\end{document}